\documentclass[11pt,a4paper,reqno]{amsart}
\usepackage[T1]{fontenc}
\usepackage{lmodern,amssymb,mathtools}
\usepackage[hmargin=1.03in,vmargin=1.03in,headheight=14pt,headsep=20pt]{geometry}
\usepackage[expansion=false]{microtype}
\usepackage[hidelinks]{hyperref}
\hypersetup{pdftitle={Boundary rigidity and the Burns--Krantz conjecture},
 pdfsubject={Holomorphic self-maps and boundary rigidity}}
\allowdisplaybreaks[2]
\newtheorem{theorem}{Theorem}[section]
\newtheorem{proposition}[theorem]{Proposition}
\newtheorem{lemma}[theorem]{Lemma}
\theoremstyle{remark}
\newtheorem{remark}[theorem]{Remark}
\numberwithin{equation}{section}
\theoremstyle{definition}
\newtheorem{definition}{Definition}[section]
\newcommand{\C}{\mathbb C}
\newcommand{\D}{\mathbb D}
\newcommand{\id}{\mathrm{id}}
\newcommand{\norm}[1]{\lVert#1\rVert}
\DeclareMathOperator{\dist}{dist}
\DeclareMathOperator{\diam}{diam}
\newcommand{\Levi}{\mathcal L}
\newcommand{\arxiv}[1]{\href{https://arxiv.org/abs/#1}{arXiv:#1}}
\newtheorem*{conjecture}{\normalfont\bfseries Conjecture}
\newcommand{\eps}{\varepsilon}
\title[Boundary rigidity and the Burns--Krantz conjecture]{Boundary rigidity and the Burns--Krantz conjecture}
\author[C. Lou]{Cheng Lou}
\author[J. Qiao]{Jianyong Qiao}
\author[H. Wang]{Hongyu Wang}
\author[Y. Zhong]{Yumin Zhong}
\address[All authors]{School of Science, Beijing University of Posts and Telecommunications, Beijing 100876, China, Key Laboratory of Mathematics and Information Networks (Beijing University of Posts and Telecommunications), Ministry of Education, China}
\email{chenglou@bupt.edu.cn;qjy@bupt.edu.cn;wanghyu@bupt.edu.cn;ymzhong@bupt.edu.cn}
\date{}
\thanks{All authors are supported by NSFC (No. 12471084), the third author is supported by the Young Scientist Program of the Ministry of Science and Technology of China (No.~2021YFA1002200)}
\begin{document}

\begin{abstract}
	 In this paper we prove the Burns--Krantz conjecture with the optimal
	 exponent $3$ and obtain a substantially stronger result
	 for bounded domains.
	 
	More precisely, let $\Omega\subset\C^n$ be a bounded domain
	and let $p\in\partial\Omega$ be a Dini-smooth boundary point.
	Without assuming pseudoconvexity or finite type, we prove
	that a holomorphic self-map $f$ of $\Omega$ is the identity
	if $f(z)-z=o(|z-p|^3)$ as $z$ approaches $p$ within a single
	non-tangential approach region.
	 We also establish a boundary rigidity theorem under an
	 interior cone condition, without assuming boundary smoothness.
\end{abstract}
\maketitle

\section{Introduction}

Cartan's classical uniqueness theorem states that if $\Omega\subset\C^n$
is a bounded domain and $f:\Omega\to\Omega$ is a holomorphic map
satisfying
\[
f(z)-z=o(|z-p|)\qquad\text{as }z\to p
\]
for some $p\in\Omega$, then $f=\id$ on $\Omega$.

In 1994, Burns and Krantz
\cite[Theorem~4.5 and Remark~1 on p.~663]{BK} extended this
result to boundary points of smoothly bounded strongly
pseudoconvex domains. More precisely, they proved that if
$\Omega\subset\C^n$ is such a domain and $f:\Omega\to\Omega$
is a holomorphic map satisfying
\[
f(z)-z=o(|z-p|^3)\qquad\text{as }\Omega\ni z\to p
\]
for some $p\in\partial\Omega$, then $f=\id$ on $\Omega$. 
For weakly pseudoconvex domains, the following conjecture
was proposed by Burns and Krantz (see \cite[pp.~311--312]{H93}
and \cite[Conjecture~1.3]{Z}).

\begin{conjecture}[\textbf{Burns--Krantz}]
	Let $\Omega\subset\C^n$ be a pseudoconvex domain of
	finite type and let $p\in\partial\Omega$. Then there exists
	an exponent $m_p>0$ depending only on the geometry of
	$\partial\Omega$ at $p$ such that if a holomorphic map
	$f:\Omega\to\Omega$ satisfies
	\[
	f(z)-z=o(|z-p|^{m_p})\qquad\text{as }\Omega\ni z\to p,
	\]
	then $f=\id$ on $\Omega$.
\end{conjecture}

Huang \cite[Theorem~0.4]{H95} confirmed this conjecture for
smoothly bounded convex domains of finite type and further
suggested that the optimal exponent should be $3$
\cite[Remark~3.6]{H95}.

Zimmer \cite[Theorem~1.5]{Z} removed the finite-type assumption
and proved that the exponent $4$ suffices for bounded convex
domains with $C^2$ boundary. He also asked whether the exponent
$4$ can be replaced by $3$ in this setting
\cite[Remark~1.6]{Z}. More generally, for an arbitrary bounded
convex domain $\Omega$, Zimmer \cite[Conjecture~1.8]{Z}
conjectured that for every $p\in\partial\Omega$, there exists
an exponent $m$ depending only on the tangent cone of $\Omega$
at $p$ such that $f(z)-z=o(|z-p|^m)$ as $\Omega\ni z\to p$
implies $f=\id$.

More recently, the authors
\cite[Section 4]{LQWZ}
answered Zimmer's question affirmatively by establishing cubic
rigidity at Dini-smooth boundary points of bounded convex domains.
They also proved Zimmer's conjecture by giving an explicit
range of admissible exponents in terms of the geometry of
the tangent cone \cite[Theorem~1.3]{LQWZ}.

In this paper, we prove the Burns--Krantz conjecture
with the optimal exponent $3$. In fact, we require
pseudoconvexity only near the boundary point in question
and impose no boundedness assumption on the domain.
For bounded domains, we establish cubic rigidity at
Dini-smooth boundary points without
any assumption of pseudoconvexity or finite type.

\begin{theorem}\label{thm:dini}
	Let $\Omega\subset\C^n$ ($n\geq1$) be a domain and let
	$p\in\partial\Omega$. Let $f:\Omega\to\Omega$ be a holomorphic
	map. Assume that one of the following conditions holds.
	\begin{enumerate}
		\item[\rm (i)] The boundary $\partial\Omega$ is $C^\infty$ and
		pseudoconvex near $p$, and $p$ is of finite D'Angelo type.
		\item[\rm (ii)] The domain $\Omega$ is bounded and $p$ is Dini-smooth.
	\end{enumerate}
	Suppose that for some $a>1$,
	\[
	f(z)-z=o(|z-p|^3)\qquad\text{as }\Gamma_a(p)\ni z\to p,
	\]
	where
	\[
	\Gamma_a(p)=\{z\in\Omega:|z-p|<a\delta_\Omega(z)\},\qquad
	\delta_\Omega(z)=\dist(z,\partial\Omega).
	\]
	Then $f=\id$ on $\Omega$.
\end{theorem}

Here and throughout the paper, a nonnegative nondecreasing
function $\omega$ on $[0,r_0)$, $r_0>0$, is called a
\emph{Dini modulus} if
\[
\int_0^{r_0}\frac{\omega(t)}{t}\,dt<\infty.
\]
We say that a boundary point $p\in\partial\Omega$ is
\emph{Dini-smooth} if $\partial\Omega$ is $C^1$ near $p$
and the inward unit normal $\nu$ satisfies
\[
|\nu(q)-\nu(p)|\leq\omega(|q-p|),\qquad
q\in\partial\Omega\cap B(p,r_0),
\]
for some $r_0>0$ and some Dini modulus $\omega$, $B(z,r)$ denotes the open Euclidean
ball in $\C^n$ centered at $z$ with radius $r$.
Note that we require Dini continuity of the unit normal only
at $p$. In particular, every $C^{1,\alpha}$-smooth boundary
point, $0<\alpha\leq1$, is Dini-smooth.

The contact condition in Theorem~\ref{thm:dini} is imposed
only in a single non-tangential approach region.
For earlier non-tangential versions of the Burns--Krantz
theorem, see Baracco, Zaitsev and Zampieri
\cite[Corollary~1.2]{BZZ} and Rong
\cite[Theorem~3.2]{R23}. Even in the unit disc, the exponent $3$ cannot be lowered
and the little-$o$ condition cannot be replaced by a big-$O$
condition (see \cite[Remark~1 on p.~663]{BK} and
\cite[Example~6.1]{LQWZ}).

Our second result does not require any boundary regularity.
We first introduce the notion of an interior cone at a boundary
point.

\begin{definition}
	Let $\Omega\subset\C^n$ be a domain and let $p\in\partial\Omega$.
	The interior cone of $\Omega$ at $p$, denoted by $C_p$,
	is the set of all $u\in\C^n$ for which there exist $\eps,\rho>0$
	such that
	\[
	B(p+tu,\eps t)\subset\Omega,\qquad 0<t<\rho.
	\]
	Let $\Theta_p$ denote the supremum of all $\theta\in(0,2\pi]$
	for which there exists a unit vector $v\in\C^n$ such that
	\[
	e^{i\varphi}v\in C_p,\qquad |\varphi|<\theta/2.
	\]
	If $C_p=\emptyset$, we set $\Theta_p=0$.
\end{definition}

\begin{theorem}\label{thm:cone}
Let $\Omega\subset\C^n$ ($n\geq1$) be a bounded domain and let
$p\in\partial\Omega$ satisfy $\Theta_p>0$.
Let $f:\Omega\to\Omega$ be a holomorphic map.
	Suppose that for some $s>1+2\pi/\Theta_p$,
	\[
	f(z)-z=O(|z-p|^s)\qquad\text{as }\Omega\ni z\to p.
	\]
	Then $f=\id$ on $\Omega$.
\end{theorem}

When $\Omega$ is convex, $C_p$ coincides with the interior
of the real tangent cone of $\Omega$ at $p$, namely,
\[
C_p=\bigcup_{\lambda>0}\lambda(\Omega-p).
\]
Thus Theorem~\ref{thm:cone} recovers the result of  \cite[Theorem~1.3]{LQWZ}.
If $\partial\Omega$ is $C^1$ near $p$, then $C_p$ is a half-space
and $\Theta_p=\pi$. In this case, Theorem~\ref{thm:cone}
applies to every $s>3$.

\section{Estimates for \texorpdfstring{$f-\id$}{f - id}}\label{sec:displacement}
Throughout this section, let $\Omega\subset\C^n$ be a domain,
$f:\Omega\to\Omega$ a holomorphic map and $U\subset\Omega$
a nonempty open set. We write $f^k$ for the $k$th iterate
of $f$, with $f^0=\id$, and assume that
\begin{equation}\label{eq:bounded}
	D:=\diam\left(\bigcup_{k\geq0}f^k(U)\right)<\infty.
\end{equation}
For a map $F$ defined on $A$, write
$\norm{F}_A=\sup_{z\in A}|F(z)|$.
For each integer $k\geq1$, define
\[
g_k=\frac{f^k-\id}{k}
=\frac1k\sum_{\ell=0}^{k-1}(f-\id)\circ f^\ell.
\]
Then $\norm{g_k}_U\leq D/k$ for every $k\geq1$.

The following lemma uses polynomial interpolation to construct
a linear combination of the $g_k$ that is uniformly small on
$U$ and approximates $g_1=f-\id$ locally with exponentially
small relative error.

\begin{lemma}\label{lem:interp}
	Let $B=B(q,R)\subset U$, $B'=B(q,R/2)$ and
	$M=\norm{f-\id}_B$.
	Suppose that $m,L$ are positive integers satisfying
	$mL^2M\leq R/32$.
	Then there exists a holomorphic map $S:\Omega\to\C^n$
	such that
	\[
	\norm{S}_U\leq\frac{4D}{m},\qquad
	\norm{f-\id-S}_{B'}\leq 3^{1-L}M.
	\]
\end{lemma}

\begin{proof}
Define the difference operator $\Delta$ on holomorphic
maps $F:\Omega\to\C^n$ by $\Delta F=F\circ f-F$.
Then $(I+\Delta)^kF=F\circ f^k$, where $I$ denotes
the identity operator. Since $\Delta\id=g_1$, the
binomial theorem gives
\begin{equation}\label{eq:newton}
 g_k=\frac1k\big[(I+\Delta)^k-I\big]\id
 =\frac1k\sum_{j=0}^{k-1}\binom{k}{j+1}\Delta^j g_1
 =g_1+\sum_{j=1}^{k-1}\frac1{j+1}\binom{k-1}{j}\Delta^j g_1.
\end{equation}
For each $j$, the coefficient of $\Delta^jg_1$ in
\eqref{eq:newton} is a polynomial in $k$ of degree $j$.
We shall use polynomial interpolation to cancel the terms
with $1\leq j<L$ while retaining $g_1$.
We first estimate the higher-order terms.

Fix $1\leq j\leq mL^2$ and put $d=R/(2j)$, so $M\leq d/16$.
For $R/2\leq s\leq R-d$ and $y\in B(q,s)$, the segment from $y$
to $f(y)$ lies in $B(q,s+M)$. Cauchy's estimate along this segment
gives
\[
 \norm{\Delta F}_{B(q,s)}
 \leq M\norm{dF}_{B(q,s+M)}
 \leq \frac{M}{d-M}\norm{F}_{B(q,s+d)}
 \leq \frac{3jM}{R}\norm{F}_{B(q,s+d)}.
\]
Applying this estimate successively with
$s=R/2,R/2+d,\ldots,R-d$, we obtain
\[
\norm{\Delta^j g_1}_{B'}
\leq\left(\frac{3jM}{R}\right)^j\norm{g_1}_B
=M\left(\frac{3jM}{R}\right)^j.
\]
Since $\binom{k-1}{j}\leq(ek/j)^j$ and $kM\leq R/32$,
it follows that
\[
\binom{k-1}{j}\norm{\Delta^j g_1}_{B'}
\leq M\left(\frac{3ekM}{R}\right)^j
\leq M\,3^{-j},
\qquad 1\leq j<k\leq mL^2.
\]
For each $z\in B'$, define the polynomial
\[
P_z(x)=\sum_{j=0}^{L-1}\frac1{j+1}
\binom{x-1}{j}\Delta^jg_1(z).
\]
Then $P_z$ has degree at most $L-1$ and $P_z(1)=g_1(z)$.
Moreover, $P_z(k)=g_k(z)$ for $1\leq k\leq L$,
since $\binom{k-1}{j}=0$ for $j\geq k$.
For $L<k\leq mL^2$, we estimate the remaining terms
in \eqref{eq:newton} as above.
Thus, for all $1\leq k\leq mL^2$,
\begin{equation}\label{eq:tail}
	|g_k(z)-P_z(k)|
	\leq M\sum_{j=L}^\infty\frac{3^{-j}}{j+1}
	\leq\frac{3M}{2(L+1)}\,3^{-L}.
\end{equation}

We choose the square nodes $k_j=mj^2$, $1\leq j\leq L$,
to ensure that the interpolation coefficients are uniformly
bounded.
Since $\deg P_z\leq L-1$, the Lagrange interpolation formula
evaluated at $x=1$ gives
\[
P_z(1)=\sum_{j=1}^L a_jP_z(k_j),\qquad
a_j=\prod_{\substack{1\leq i\leq L\\i\ne j}}
\frac{1-mi^2}{mj^2-mi^2}.
\]
In particular,
\[
|a_j|\leq\prod_{\substack{1\leq i\leq L\\i\ne j}}
\frac{i^2}{|j^2-i^2|}
=\frac{2(L!)^2}{(L-j)!(L+j)!}\leq2.
\]
Set $S=\sum_{j=1}^L a_jg_{k_j}$. Recalling that
$\norm{g_k}_U\leq D/k$, we obtain
\[
 \norm{S}_U\leq D\sum_{j=1}^L\frac{|a_j|}{k_j}
 \leq\frac{2D}{m}\sum_{j=1}^L\frac1{j^2}\leq\frac{4D}{m}.
\]
For $z\in B'$, by \eqref{eq:tail}  we obtain
\begin{align*}
 |g_1(z)-S(z)|
 &=\left|\sum_{j=1}^L a_j\big(P_z(k_j)-g_{k_j}(z)\big)\right|
 \leq\frac{3M}{2(L+1)}\,3^{-L}\sum_{j=1}^L |a_j|\\
 &\leq\frac{L}{L+1}\,3^{1-L}M\leq3^{1-L}M.\qedhere
\end{align*}
\end{proof}

\begin{lemma}\label{lem:disc}
Let $\Phi:\D\to U$ be holomorphic and $f\ne\id$. There is a
constant $C=C(f,U,\Phi)>0$ such that whenever $r>0$,
$a+r\D\subset\D$ and $B=B(q,R)\subset U$,
\begin{equation}\label{eq:balls}
 \Phi(a+r\D)\subset B\left(q,\frac R2\right)
 \quad\Longrightarrow\quad \norm{f-\id}_B\geq CRr^2.
\end{equation}
\end{lemma}

\begin{proof}
Assume $\Phi(a+r\D)\subset B(q,R/2)$ and write $M=\norm{f-\id}_B$.
First suppose $f\circ\Phi\ne\Phi$. Fix $|b|<1/2$ such that
$d=|f(\Phi(b))-\Phi(b)|>0$ and set
\[
 T(z)=\frac{b-z}{1-\bar b z},\qquad \psi(\zeta)=T\big(T(a)\zeta\big).
\]
Then $\psi(\overline\D)\subset\D$, $\psi(0)=b$ and $\psi(1)=a$.
Since $|T'(z)|=\frac{1-|b|^2}{|1-\bar b z|^2}
\leq\frac{1+|b|}{1-|b|}\leq3$ for $z\in\D$, we have
\[
 |\psi(e^{i\tau})-a|\leq3|T(a)|\,|e^{i\tau}-1|
 \leq3|T(a)|\,|\tau|<r\qquad\left(|\tau|\leq\frac r3\right).
\]
Thus
\[
 (\Phi\circ\psi)(e^{i\tau})\in\Phi(a+r\D)\subset B\left(q,\frac R2\right)
 \qquad\left(|\tau|\leq\frac r3\right).
\]

Suppose that $m,L\geq1$ are integers satisfying $mL^2M\leq R/32$.
Choose $S$ as in Lemma~\ref{lem:interp} and put $G=f-\id-S$.
Since $M\leq D$, we have
\[
 \norm{G}_U\leq D+\frac{4D}{m}\leq5D,\qquad
 \norm{G}_{B(q,R/2)}\leq3^{1-L}M\leq5D\,3^{-L}.
\]
Thus $|G\circ\Phi\circ\psi|\leq5D\,3^{-L}$ on the arc $|\tau|\leq r/3$,
which occupies a fraction $r/(3\pi)$ of the unit circle.
The submean inequality at zero for $\log|G\circ\Phi\circ\psi|$ gives
\[
 \log|G(\Phi(b))|\leq\frac r{3\pi}\log(5D\,3^{-L})
 +\left(1-\frac r{3\pi}\right)\log(5D)
 =\log(5D)-\frac{Lr}{3\pi}\log3.
\]
Thus $|G(\Phi(b))|\leq5D\,3^{-Lr/(3\pi)}$, and hence
\[
 d\leq\frac{4D}{m}+|G(\Phi(b))|
 \leq\frac{4D}{m}+5D\,3^{-Lr/(3\pi)}.
\]

The desired lower bound $M\geq CRr^2$ suggests taking $L$ of order
$1/r$. At this scale, we can still make $Lr$ sufficiently large.
Indeed, take $L=\lceil m/r\rceil$ with $m$ so large that
\[
 \frac{4D}{m}+5D\,3^{-m/(3\pi)}<d.
\]
Since $Lr\geq m$, we obtain a contradiction. Thus $mL^2M>R/32$ and,
since $L\leq2m/r$,
\[
 M>\frac{R}{32mL^2}\geq\frac{Rr^2}{128m^3}.
\]

Suppose now that $f\circ\Phi=\Phi$ and put $A(\zeta)=df_{\Phi(\zeta)}$.
Since $\Phi(\zeta)$ is a fixed point of $f$, the chain rule gives
\[
 A(\zeta)^k=d(f^k)_{\Phi(\zeta)}\qquad(k\geq1).
\]
For each $\zeta\in\D$, the right-hand side is uniformly bounded
in $k$ by Cauchy's estimate and \eqref{eq:bounded}. Thus all
eigenvalues of $A(\zeta)$ lie in $\overline\D$.

Consequently, the function
\[
u(\zeta)=n-\operatorname{Re}\operatorname{tr} A(\zeta)
\]
is nonnegative and harmonic on $\D$
(cf.~\cite[proof of Theorem~2.2]{H95}).

We claim that $u(0)>0$. Otherwise, all eigenvalues of
$A(0)$ equal $1$. Since the powers of $A(0)$ are bounded,
there are no nontrivial Jordan blocks, and hence $A(0)=I$.
We now follow the usual proof of Cartan's uniqueness
theorem. Since $f\ne\id$, let $P_m$ be the first nonzero
homogeneous term in the Taylor expansion of $f-\id$ at
$\Phi(0)$, where $m\geq2$. A simple induction shows that
the corresponding term in the Taylor expansion of
$f^k-\id$ is $kP_m$. On the other hand, by
\eqref{eq:bounded} and Cauchy's estimates on a fixed ball
centered at $\Phi(0)$ and contained in $U$, the coefficients
of $kP_m$ are uniformly bounded in $k$, a contradiction.

By Harnack's inequality and the inclusion $a+r\D\subset\D$,
\[
 u(a)\geq\frac{1-|a|}{1+|a|}u(0)\geq\frac r2 u(0).
\]
On the other hand, since $\Phi(a)\in B(q,R/2)$, Cauchy's estimate
applied to $f-\id$ gives
\[
 u(a)\leq|\operatorname{tr}(I-A(a))|
 \leq n\|I-A(a)\|=n\|d(f-\id)_{\Phi(a)}\|\leq\frac{2nM}{R}.
\]
Combining these inequalities yields the stronger lower bound
\[
 M\geq\frac{u(0)}{4n}Rr.\qedhere
\]
\end{proof}

We normalize the Poincar\'e distance $k_W$ and density $\lambda_W$
on a simply connected proper planar domain $W$ by
$\lambda_\D(\zeta)=(1-|\zeta|^2)^{-1}$.

\begin{lemma}\label{lem:slice}
Let $\ell$ be a complex line through $p\in\partial\Omega$, and let
$W\subset U\cap\ell$ be a simply connected domain. Fix $a\in W$ and
$c>0$. If $f\ne\id$, there exists a constant $C>0$ such that
for every $q\in W$, with $t=|q-p|$,
\begin{equation}\label{eq:slice}
 B(q,ct)\subset U\quad\Longrightarrow\quad
 \norm{f-\id}_{B(q,ct)}\geq Ct e^{-4k_W(a,q)}.
\end{equation}
\end{lemma}

\begin{proof}
Fix a Riemann map $\Phi:\D\to W$ with $\Phi(0)=a$. Write $q=\Phi(b)$
and put $h=1-|b|$. Since
\[
 k_W(a,q)=k_\D(0,b)=\frac12\log\frac{1+|b|}{1-|b|},
\]
we have $h=(1+|b|)e^{-2k_W(a,q)}$.

Since $b+h\D\subset\D$, the map
\[
 \Phi_b(\zeta)=\Phi(b+h\zeta)
\]
is univalent on $\D$ and satisfies $\Phi_b(0)=q$.
As $\Phi_b$ omits $p$, the Koebe quarter theorem gives
\[
 |\Phi_b'(0)|\leq4|q-p|=4t.
\]
The Koebe growth theorem then yields
\[
 |\Phi_b(\zeta)-q|
 \leq\frac{|\zeta|}{(1-|\zeta|)^2}|\Phi_b'(0)|
 \leq\frac{4t|\zeta|}{(1-|\zeta|)^2}.
\]
Choose $\eta\in(0,1)$ such that $\frac{4\eta}{(1-\eta)^2}\leq\frac c2$.
Then
\[
 \Phi(b+\eta h\D)=\Phi_b(\eta\D)
 \subset B\left(q,\frac{ct}{2}\right).
\]
If $B(q,ct)\subset U$, applying Lemma~\ref{lem:disc} to the fixed
disc $\Phi$ gives
\[
 \norm{f-\id}_{B(q,ct)}\geq C(f,U,\Phi)\,ct(\eta h)^2
 \geq Ct e^{-4k_W(a,q)}.\qedhere
\]
\end{proof}
Theorems \ref{thm:dini} and \ref{thm:cone} follow from the following proposition,
which gives a boundary rigidity criterion at the critical
exponent $1+2\pi/\theta$. It suffices to assume that
the iterates of $f$ are uniformly bounded on a suitable
open subset of $\Omega$ and that the contact condition
holds on a sequence of interior balls. The key observation is that the Dini condition on $\omega$
allows us to obtain, up to an additive constant, the same
upper bound for the Poincar\'e distance along the bisector
as in a sector of angle $\theta$.

\begin{proposition}\label{prop:sector}
Let $\Omega\subset\C^n$ ($n\geq1$) be a domain and let
$p\in\partial\Omega$. Let $f:\Omega\to\Omega$ be a holomorphic
map. Suppose that $U\subset\Omega$ is a nonempty open set
on which the iterates of $f$ are uniformly bounded.
Assume that there exist a unit vector $v\in\C^n$, an angle
$0<\theta\leq2\pi$, a number $\rho>0$ and a Dini modulus
$\omega$ on $[0,\rho)$ such that
	\begin{equation}\label{eq:sector}
		p+te^{i\varphi}v\in U
		\qquad\text{for }0<t<\rho,\quad |\varphi|<\theta/2-\omega(t).
	\end{equation}
	Suppose further that there exist $c>0$ and a sequence
	$t_j\downarrow0$ such that
	\[
	B_j:=B(p+t_jv,ct_j)\subset U,\qquad
	\norm{f-\id}_{B_j}=o(t_j^{1+2\pi/\theta}).
	\]
	Then $f=\id$ on $\Omega$.
\end{proposition}

\begin{proof}[Proof of Proposition~\ref{prop:sector}]
	Identify the complex line $\ell=p+\C v$ with $\C$ via $p+zv\mapsto z$.
	Choose $0<r_0<\min(1,\rho)$ with $\omega(r_0)<\theta/4$ and put
	\[
	S_r=\left\{z:0<|z|<r,\ |\arg z|<\frac{\theta}{2}-\omega(r)\right\},
	\qquad W=\bigcup_{0<r<r_0}S_r.
	\]
	By \eqref{eq:sector} and the monotonicity of $\omega$, we have
	$W\subset U\cap\ell$. The homotopy $z\mapsto |z|e^{i(1-s)\arg z}$,
	$0\leq s\leq1$, retracts $W$ onto $(0,r_0)$, so $W$ is simply connected.
	
	By Lemma~\ref{lem:slice}, it suffices to show that, for some fixed
	$a\in(0,r_0)$,
	\[
	k_W(a,t)\leq\frac{\pi}{2\theta}\log\frac1t+O(1)
	\qquad(t\downarrow0).
	\]
	To bound $\lambda_W(t)$ from above, we first estimate $\lambda_{S_r}(t)$
	for $0<t<r<r_0$ and then choose a suitable $r$ for each $t$.
	Set $\alpha=\pi/(\theta-2\omega(r))$. The principal branch of
	$z\mapsto(z/r)^\alpha$ maps $S_r$ conformally onto the right half
	of $\D$. Composing the inverse map with $\zeta\mapsto(1+\zeta)/2$
	gives a holomorphic map
	\[
	\psi:\D\to S_r,\qquad
	\psi(\zeta)=r\left(\frac{1+\zeta}{2}\right)^{1/\alpha}.
	\]
	For $u=(t/r)^\alpha$, we have $\psi(2u-1)=t$ and
	$\psi'(2u-1)=t/(2\alpha u)$. Since $S_r\subset W$, the Schwarz--Pick
	lemma gives
	\[
	\lambda_W(t)\leq\lambda_{S_r}(t)
	\leq\frac{\lambda_\D(2u-1)}{|\psi'(2u-1)|}
	=\frac{2\alpha u}{t\big(1-(2u-1)^2\big)}
	=\frac{\alpha}{2t(1-u)}.
	\]
	Since $1/2\leq\alpha<2\pi/\theta$, we have
	\[
	\alpha-\frac{\pi}{\theta}
	=\frac{2\alpha}{\theta}\omega(r)
	\leq\frac{4\pi}{\theta^2}\omega(r),\qquad
	u=\left(\frac tr\right)^\alpha\leq\sqrt{\frac tr}.
	\]
	Thus there exists a constant $C=C(\theta)>0$ such that, whenever
	$t/r\leq1/4$,
	\[
	\lambda_W(t)\leq\frac{\alpha}{2t}+\frac{\alpha u}{2t(1-u)}
	\leq\frac{\pi}{2\theta t}
	+\frac Ct\left(\omega(r)+\sqrt{\frac tr}\right).
	\]
	Taking $r=\sqrt t$ so that $r=t/r$, we obtain, for all sufficiently
	small $t>0$,
	\[
	\lambda_W(t)\leq\frac{\pi}{2\theta t}
	+\frac Ct\big(\omega(\sqrt t)+t^{1/4}\big).
	\]
	Fix a sufficiently small $a\in(0,r_0^2)$. By the Dini condition,
	\[
	\int_0^a\frac Ct\big(\omega(\sqrt t)+t^{1/4}\big)\,dt
	=2C\int_0^{\sqrt a}\frac{\omega(s)}s\,ds+4Ca^{1/4}<\infty.
	\]
	For $0<t<a$, integration along the positive real axis gives
	\[
	k_W(a,t)\leq\int_t^a\lambda_W(s)\,ds
	\leq\frac{\pi}{2\theta}\log\frac1t+O(1).
	\]
	If $f\ne\id$, Lemma~\ref{lem:slice} gives, for all sufficiently large $j$,
	\[
	\norm{f-\id}_{B_j}\geq C_1t_j e^{-4k_W(a,t_j)}
	\geq C_2t_j^{1+2\pi/\theta},
	\]
	contrary to the hypothesis.
\end{proof}

\section{Local boundedness of the iterates at a point of finite type}
\label{sec:local}

Since the domain in Theorem~\ref{thm:dini}(i) need not be
bounded, we shall verify \eqref{eq:bounded} on an interior
ball tangent to $\partial\Omega$ at $p$. We begin with a
localization estimate for holomorphic discs.

\begin{lemma}\label{lem:exit}
	Let $\Omega\subset\C^n$ $(n\geq1)$ be a domain and let
	$p\in\partial\Omega$. Suppose that $\partial\Omega$ is
	$C^\infty$ and pseudoconvex near $p$ and that $p$ is of
	finite D'Angelo type.
	Then there exist constants $s,C>0$ such that for every
	holomorphic map $F:\D\to\Omega$ with $|F(0)-p|<s$ and
	every $\alpha\in\D$,
	\begin{equation}\label{eq:exit}
		|F(\alpha)-p|\geq 2s
		\quad\Longrightarrow\quad
		-\log|\alpha|\leq C|F(0)-p|.
	\end{equation}
\end{lemma}

\begin{proof}

By translation, we may assume that $p=0$.
We first observe that it suffices to construct a negative
plurisubharmonic peak function $v$ for $\Omega$ at $0$
satisfying
\(
-v(z)\leq C|z|
\)
for $z\in\Omega$ sufficiently close to $0$.
Indeed, given such a function $v$, the localization
argument of Forn\ae ss and Nikolov
\cite[proof of Theorem~1]{FN} yields constants $s,m>0$
such that
\[
|\alpha|\geq\exp\big(mv(F(0))\big)
\]
whenever $F:\D\to\Omega$ is holomorphic,
$|F(0)|<s$ and $|F(\alpha)|\geq2s$.
Consequently,
\[
-\log|\alpha|\leq-mv(F(0))\leq mC|F(0)|,
\]
which gives \eqref{eq:exit}.

We now construct such a peak function.
Write $\delta=\delta_\Omega$, let $\rho$ be the signed
distance, negative on $\Omega$, and denote the Levi form
by $\Levi$.
	For an even integer $N>2$ to be chosen below,
	set $\sigma=\frac{2}{N}$ and $T=-\rho+|z|^N$.
	Since $|z|^N\leq T(z)\leq 2|z|$ for $z\in\Omega$ near $0$,
	the function $-T$ peaks at $0$ and has the required growth,
	but need not be plurisubharmonic. We therefore seek a corrected
	function of the form $u=-T+O(T^{1+\sigma})$.
	
	We first estimate the Levi form of $\rho$. Decompose
	$X\in\C^n$ into its complex tangential and normal components
	at the nearest boundary point $q$. The tangential Levi form
	is nonnegative there, and the normal component has length
	at most $C|\partial\rho(z)X|$ since $\rho$ is the signed
	distance. Hence
	\[
	\Levi_\rho(z;X)
	\geq \Levi_\rho(q;X)-C\delta(z)|X|^2
	\geq -C'\big(|\partial\rho(z)X|\,|X|+\delta(z)|X|^2\big).
	\]
	To control the mixed term, we add $\delta^{1+\sigma}$ to
	$\rho$. Writing $a=\partial\rho(z)X$, we obtain for small
	$\delta$
	\begin{align*}
		\Levi_{\rho+\delta^{1+\sigma}}(z;X)
		&=\big[1-(1+\sigma)\delta^\sigma\big]\Levi_\rho(z;X)
		+\sigma(1+\sigma)\delta^{\sigma-1}|a|^2\\
		&\geq c\delta^{\sigma-1}|a|^2-C|a|\,|X|-C\delta|X|^2\\
		&\geq -C'\delta^{1-\sigma}|X|^2,
	\end{align*}
	where the last inequality follows by completing the square
	in $|a|$. Now set $S=T-\delta^{1+\sigma}$, so that
	$-S=\rho+\delta^{1+\sigma}-|z|^N$.
	Since $\Levi_{|z|^N}\leq C|z|^{N-2}I$ and
	$|z|^{N-2}=(|z|^N)^{1-\sigma}$, we obtain
	\[
	\Levi_{-S}\geq -C\big(\delta^{1-\sigma}+|z|^{N-2}\big)I
	\geq -C'T^{1-\sigma}I.
	\]
	
	We now use the finite type assumption to absorb the remaining
	error. By 
	\cite[Theorem~9.2]{Cat} and 
	\cite[Section~4, (17)--(19)]{Str}, there exist a neighborhood
	$V$ of $0$, constants $c_0,\eps>0$ and a continuous
	plurisubharmonic function $g$ on $\Omega\cap V$ such that
	$-2\leq g\leq -1$ (after an affine normalization) and
	\begin{equation}\label{eq:cat}
		\Levi_g\geq c_0\delta^{-2\eps}I
	\end{equation}
	in the sense of currents.
	
	Choose $N$ so large that $\sigma<\eps$. To use
	\eqref{eq:cat} without estimating $\partial g$, we set
	\[
	u=-S+\frac{S^{1+\sigma}}{(-g)^\sigma}.
	\]
	To prove that $u$ is plurisubharmonic, fix $z\in\Omega$
	sufficiently close to $0$ and put $b=\frac{S(z)}{-g(z)}$.
	By convexity,
	\[
	x^{1+\sigma}\geq (1+\sigma)b^\sigma x-\sigma b^{1+\sigma}
	\qquad (x>0),
	\]
	with equality at $x=b$. Taking $x=\frac{S(w)}{-g(w)}$,
	multiplying by $-g(w)$ and subtracting $S(w)$, we obtain
	\[
	u(w)\geq u_b(w):=
	-\big[1-(1+\sigma)b^\sigma\big]S(w)
	+\sigma b^{1+\sigma}g(w),
	\]
	with equality at $w=z$.
	
	Since $b\asymp T(z)$, we have $0<1-(1+\sigma)b^\sigma<1$.
	Choose a neighborhood of $z$ in $\Omega\cap V$ on which
	$\frac{T(z)}{2}<T(w)<2T(z)$, so that $b\asymp T(w)$.
	As $b$ is fixed, the estimate for $\Levi_{-S}$ and
	\eqref{eq:cat} give, in the sense of currents on this
	neighborhood,
	\begin{align*}
		\Levi_{u_b}
		&=\big[1-(1+\sigma)b^\sigma\big]\Levi_{-S}
		+\sigma b^{1+\sigma}\Levi_g\\
		&\geq\big(cT^{1+\sigma}\delta^{-2\eps}-CT^{1-\sigma}\big)I
		\geq\big(cT^{1+\sigma-2\eps}-CT^{1-\sigma}\big)I
		\geq 0,
	\end{align*}
	since $\delta\leq T$ and $\sigma<\eps$.
	Thus $u_b$ is plurisubharmonic near $z$.
	Since $u\geq u_b$ and $u(z)=u_b(z)$, the submean inequality
	for $u_b$ on each complex line through $z$ also holds for
	$u$ at $z$. The continuous function $u$ is therefore
	plurisubharmonic near $0$ in $\Omega$.
	
	Since $-2\leq g\leq -1$, we have
	$0\leq u+T\leq 2T^{1+\sigma}$. Hence, for small $T$,
	\[
	-T\leq u\leq -\frac{T}{2}\leq -\frac{|z|^N}{2}.
	\]
	Thus, for sufficiently small $\gamma>0$, we may extend
	$\max\{u,-\gamma\}$ by $-\gamma$ outside a small ball
	about $0$. The resulting plurisubharmonic peak function
	$v$ on $\Omega$ agrees with $u$ near $0$ and satisfies
	\[
	-v(z)=-u(z)\leq T(z)=\delta(z)+|z|^N\leq 2|z|.\qedhere
	\]
\end{proof}

We now apply Lemma~\ref{lem:exit} to the iterates of a
holomorphic self-map. It suffices to assume first-order
contact with the identity on a sequence of interior balls
centered along the inward normal.

\begin{lemma}\label{lem:tangent}
	Let $\Omega\subset\C^n$ $(n\geq1)$ be a domain and let
	$p\in\partial\Omega$. Suppose that $\partial\Omega$ is
	$C^\infty$ and pseudoconvex near $p$ and that $p$ is of
	finite D'Angelo type.
	Let $f:\Omega\to\Omega$ be a holomorphic map and let
	$\nu(p)$ denote the inward unit normal at $p$.
	Suppose that for some $0<c<1$ and some sequence
	$t_j\downarrow0$,
	\[
	B_j:=B(p+t_j\nu(p),ct_j)\subset\Omega,\qquad
	\norm{f-\id}_{B_j}=o(t_j).
	\]
	Then there exists $r>0$ such that
	$D_r:=B(p+r\nu(p),r)\subset\Omega$ and
	$\bigcup_{k\geq0}f^k(D_r)$ is bounded.
\end{lemma}

\begin{proof}
	Choose unitary coordinates centered at $p$ in which
	$\nu(p)=e_1$. Write $q_t=te_1$, $D_t=B(te_1,t)$ and
	$M_j=\norm{f-\id}_{B_j}$.
	Choose $R>0$ such that $D_R\subset\Omega$ and let $s,C$
	be as in Lemma~\ref{lem:exit}. We claim that
	\[
	f^k(D_r)\subset B(0,2s)\qquad(k\geq0),
	\qquad r=\frac{R}{1+CR}.
	\]
	
	Fix $k\geq0$ and suppose that $z\in D_R$ satisfies
	$|f^k(z)|\geq2s$. For all sufficiently large $j$,
	we have $q_{t_j}\in D_R$ and $kM_j<ct_j$, so induction
	gives
	\[
	|f^\ell(q_{t_j})-q_{t_j}|\leq\ell M_j<ct_j
	\qquad(0\leq\ell\leq k).
	\]
	In particular, $|f^k(q_{t_j})|=t_j+o(t_j)<s$.
	For $0<t<2R$, the biholomorphism $A_t$ from $D_R$ onto
	the unit ball $\mathbb B^n$ given by
	\[
	A_t(w)=
	\frac{\big(R(w_1-t),\sqrt{2Rt-t^2}\,w'\big)}
	{Rt+(R-t)w_1},
	\qquad w=(w_1,w'),
	\]
	maps $q_t$ to $0$. Since $z\ne q_{t_j}$, we may set
	\[
	\eta_j=|A_{t_j}(z)|\in(0,1),\qquad
	\Phi_j(\zeta)=A_{t_j}^{-1}\left(
	\zeta\,\frac{A_{t_j}(z)}{\eta_j}\right).
	\]
	Then $\Phi_j:\D\to D_R$ is an analytic disc with
	$\Phi_j(0)=q_{t_j}$ and $\Phi_j(\eta_j)=z$.
	Applying \eqref{eq:exit} to $f^k\circ\Phi_j$, we obtain
	\[
	\frac{(2R-t_j)(2R\operatorname{Re}z_1-|z|^2)}
	{2|Rt_j+(R-t_j)z_1|^2}
	=\frac{1-\eta_j^2}{2t_j}
	\leq\frac{-\log\eta_j}{t_j}
	\leq C\frac{|f^k(q_{t_j})|}{t_j}
	=C+o(1).
	\]
	Letting $j\to\infty$ gives
	\[
	\frac{2R\operatorname{Re}z_1-|z|^2}{R|z_1|^2}\leq C,
	\]
Hence
\[
2\operatorname{Re}z_1
\leq\frac{|z|^2}{R}+C|z_1|^2
\leq\left(\frac1R+C\right)|z|^2
=\frac{|z|^2}{r}.
\]
Thus $z\notin D_r$, proving the claim.
\end{proof}
\section{Proofs of the main results}\label{sec:sector}
We now apply Proposition~\ref{prop:sector} to prove
Theorems~\ref{thm:dini} and~\ref{thm:cone}.

\begin{proof}[Proof of Theorem~\ref{thm:dini}]
Choose unitary coordinates centered at $p$ such that
$v:=\nu(p)=e_1$. Write $z=(x+iy,Z)\in\C\times\C^{n-1}$
and put $Y=(y,Z)$. In both cases, $\Omega$ is locally
given by $x>F(Y)$, where $F$ is of class $C^1$ with
$F(0)=0$ and $\nabla F(0)=0$.

For $t>0$, set $q_t=p+tv$. We first show that
$B(q_t,ct)\subset\Gamma_a(p)$ for some $c>0$ and all
sufficiently small $t>0$. To this end, choose $c>0$
such that $1+c<a(1-2c)$. Since $\nabla F(0)=0$, we have
$|F(Y)|\leq c|Y|$ for $|Y|$ sufficiently small.
Thus, for all sufficiently small $t>0$, every point of
$B(q_t,(1-c)t)$ satisfies
\[
F(Y)\leq c|Y|<ct<x.
\]
Hence $\delta_\Omega(q_t)\geq(1-c)t$. For $z\in B(q_t,ct)$,
we therefore have
\[
\delta_\Omega(z)\geq(1-2c)t,\qquad
|z-p|\leq(1+c)t<a\delta_\Omega(z).
\]
Thus $B(q_t,ct)\subset\Gamma_a(p)$, and it follows from
the hypothesis on $f$ that
\[
\norm{f-\id}_{B(q_t,ct)}=o(t^3)
\qquad\text{as }t\downarrow0.
\]

In what follows, we shall only use the fact that for some
$0<c<1$ and some sequence $t_j\downarrow0$,
\[
B_j:=B(q_{t_j},ct_j)\subset\Omega,\qquad
\norm{f-\id}_{B_j}=o(t_j^3).
\]
We now verify the remaining hypotheses of
Proposition~\ref{prop:sector} with $\theta=\pi$
in each of the two cases.

\smallskip\noindent
\emph{Case {\rm(i)}.} Since $\norm{f-\id}_{B_j}=o(t_j)$,
Lemma~\ref{lem:tangent} yields an interior ball
$U=B(p+rv,r)$ satisfying \eqref{eq:bounded}.
For $0<t<r$, we clearly have
$B(q_t,ct)\subset B(q_t,t)\subset U$. Moreover,
\[
p+te^{i\varphi}v\in U
\quad\Longleftrightarrow\quad
|te^{i\varphi}-r|<r
\quad\Longleftrightarrow\quad
\cos\varphi>\frac{t}{2r}.
\]
Thus \eqref{eq:sector} holds with the Dini modulus
$\omega(t)=\arcsin\left(\frac{t}{2r}\right)$ on $[0,r)$.

	\smallskip\noindent
	\emph{Case {\rm(ii)}.} Since $\Omega$ is bounded,
	\eqref{eq:bounded} holds with $U=\Omega$.
	By the Dini smoothness of $p$ and the local Lipschitz
	continuity of the graph parametrization, the formula
	\[
	\nu(Y)=\frac{(1,-\nabla F(Y))}{\sqrt{1+|\nabla F(Y)|^2}}
	\]
	shows that $\nabla F$ is Dini continuous at $0$.
	Since $F(0)=0$ and $\nabla F(0)=0$, the mean value
	theorem gives
	\[
	|F(Y)|\leq |Y|\sup_{|\xi|\leq|Y|}|\nabla F(\xi)|
	\leq |Y|\omega(|Y|)
	\]
	for some Dini modulus $\omega$ and all sufficiently
	small $|Y|$.
	
	On the complex normal line $Z=0$, write $x+iy=te^{i\varphi}$.
	For all sufficiently small $t>0$ and
	$|\varphi|<\pi/2-\omega(t)$, we have
	\[
	x>|y|\tan\omega(t)\geq |y|\omega(t)\geq F(y,0).
	\]
	Thus \eqref{eq:sector} holds with $\theta=\pi$.
	
	In both cases, Proposition~\ref{prop:sector} yields
	$f=\id$ on $\Omega$.
\end{proof}

\begin{proof}[Proof of Theorem~\ref{thm:cone}]
	Since $\Omega$ is bounded, \eqref{eq:bounded} holds with
	$U=\Omega$. Choose $\theta$ such that
	\[
	\frac{2\pi}{s-1}<\theta<\Theta_p.
	\]
	By the definition of $\Theta_p$, there exists a unit vector
	$v\in\C^n$ such that
	\[
	K:=\left\{e^{i\varphi}v:|\varphi|\leq\frac{\theta}{2}\right\}
	\subset C_p.
	\]
	By the definition of $C_p$ and the compactness of $K$,
	there exist $c,\rho>0$ such that
	\[
	B(p+tu,ct)\subset\Omega,\qquad u\in K,\quad 0<t<\rho.
	\]
	In particular, \eqref{eq:sector} holds with $\omega\equiv0$.
	Since $v\in K$ and $s>1+2\pi/\theta$, we have
	\[
	\norm{f-\id}_{B(p+tv,ct)}
	=O(t^s)=o(t^{1+2\pi/\theta})
	\qquad\text{as }t\downarrow0.
	\]
	Proposition~\ref{prop:sector} now yields $f=\id$ on $\Omega$.
\end{proof}
\begin{remark}
	The bound $s>1+2\pi/\Theta_p$ in Theorem~\ref{thm:cone}
	is sharp for every $\Theta_p\in(0,2\pi]$. This follows
	readily by conjugating the planar example with angle $\pi$
	in \cite[Example~6.2]{LQWZ} by the power map
	$z\mapsto z^{\Theta_p/\pi}$.
\end{remark}
\section*{Acknowledgments}
The authors thank GPT-6.3(Open AI) for its assistance in the preparation of this paper and take full responsibility for the correctness of its contents.

\end{document}